\documentclass[11pt]{article}
\usepackage[letterpaper,margin=1in]{geometry}
\usepackage[T1]{fontenc}\usepackage{lmodern}
\usepackage{amsmath,amssymb,amsthm}
\usepackage{hyperref,microtype}
\hypersetup{colorlinks=true,urlcolor=blue,linkcolor=blue,citecolor=blue,
 pdftitle={A Sharp Refinement and an Exact Symmetric Identity for an Inequality on the Sides of a Triangle},
 pdfauthor={Anatoly Eydelzon}}
\newtheorem{theorem}{Theorem}[section]
\newtheorem{corollary}[theorem]{Corollary}
\theoremstyle{remark}\newtheorem{remark}[theorem]{Remark}

\title{A Sharp Refinement and an Exact Symmetric Identity\\ for an Inequality on the Sides of a Triangle}
\author{Anatoly Eydelzon\\[2pt]\small Department of Mathematical Sciences\\\small The University of Texas at Dallas\\\small Email: \href{mailto:anatoly@utdallas.edu}{anatoly@utdallas.edu}}
\date{}
\begin{document}
\maketitle
\begin{abstract}
A textbook exercise asks to prove that $\frac{a}{b+c-a}+\frac{b}{c+a-b}+\frac{c}{a+b-c}\ge3$ for the sides of a triangle. The left-hand side equals $2R/r-1$, so the exercise is Euler's inequality $R\ge2r$ in disguise. Writing a polynomial identity of D.~B.~Leep (2007) in the side lengths gives an exact symmetric sum-of-squares formula for the deficit. It proves the sharp refinement with constant $16$, which is Aliyev's sharp form $R/r\ge2+8\sum(a-b)^2/(a+b+c)^2$ of Euler's inequality, and it shows that equality holds only for the equilateral triangle and for side ratios $2:3:3$. The same identity gives the refinement $\frac{\alpha}{\beta+\gamma}+\frac{\beta}{\gamma+\alpha}+\frac{\gamma}{\alpha+\beta}\ge\frac32+\frac{(\alpha-\beta)^2+(\beta-\gamma)^2+(\gamma-\alpha)^2}{(\alpha+\beta+\gamma)^2}$ of Nesbitt's inequality, with the best constant $1$. The note is expository; the main identity and the sharp constant are due to Leep and to Aliyev.
\end{abstract}

\section{Introduction}
Problem 1.1.46 in Sedrakyan and Sedrakyan \cite{sed} asks to prove that the sides $a,b,c$ of a nondegenerate triangle satisfy
\begin{equation}\label{orig}
 L:=\frac{a}{b+c-a}+\frac{b}{c+a-b}+\frac{c}{a+b-c}\geq 3 .
\end{equation}
This note quantifies the deficit in \eqref{orig} by a sharp quadratic term and expresses the remaining deficit as an explicit symmetric sum of squares.

\paragraph{The exercise is Euler's inequality.} Let $s=(a+b+c)/2$, and let $R$ and $r$ be the circumradius and the inradius. Since $\frac{a}{b+c-a}=\frac{s}{2(s-a)}-\frac12$, the standard identities $(s-a)(s-b)(s-c)=r^2s$ and $(s-a)(s-b)+(s-b)(s-c)+(s-c)(s-a)=r(4R+r)$ \cite{bottema,mitrinovic} give $\sum\frac1{s-a}=\frac{4R+r}{rs}$, and therefore
\begin{equation}\label{euler}
 L=\frac{2R}{r}-1 .
\end{equation}
So \eqref{orig} is exactly Euler's inequality $R\ge2r$, which follows from the distance formula $OI^2=R(R-2r)$ of Chapple \cite{chapple} and Euler \cite{euler} (see \cite{mackay,mitrinovic} for the history); in the form $\sum\frac1{s-a}\ge\frac9s$ it is item 1.15 of Bottema et al.\ \cite{bottema}. For example, for the triangle $4,5,6$ one has $L=\frac{25}7$, $R=\frac8{\sqrt7}$, $r=\frac{\sqrt7}2$, and indeed $\frac{2R}r-1=\frac{25}7$.

\paragraph{Priority.} The sharp refinement in Section~\ref{sec:sharp} is, by \eqref{euler}, Aliyev's sharp form of Euler's inequality \cite{aliyev2007,aliyev2009,aliyev2024}, and the polynomial identity behind the decomposition in Section~\ref{sec:dec} is the identity in Leep's solution \cite{leep} of Aliyev's \emph{Monthly} Problem 11199. The first version of this note did not mention these sources; this version credits them. What the note adds is the form of the identity in the side lengths and its consequence for Nesbitt's inequality (Section~\ref{sec:nesbitt}).

\paragraph{Notation.} Put $x=b+c-a$, $y=c+a-b$, and $z=a+b-c$. These variables are positive, and conversely any positive $x,y,z$ determine triangle sides $a=(y+z)/2$, $b=(z+x)/2$, $c=(x+y)/2$. A cyclic sum runs over $(x,y,z),(y,z,x),(z,x,y)$, or over the corresponding triples of side lengths. Direct substitution gives
\begin{equation}\label{gap}
 L-3=\frac12\sum_{\rm cyc}\frac{(x-y)^2}{xy}.
\end{equation}
In particular, \eqref{orig} is equivalent to the arithmetic mean--harmonic mean inequality for $x,y,z$ \cite{hlp}, and equality holds exactly when $a=b=c$.

\section{An exact symmetric decomposition}\label{sec:dec}
Write $P=a+b+c$ and $D=(a-b)^2+(b-c)^2+(c-a)^2$.
\begin{theorem}\label{main}
For every nondegenerate triangle,
\begin{equation}\label{mainid}
 L=3+\frac{16D}{P^2}+
 \frac{2}{P^2}\sum_{\rm cyc}
 \frac{(a-b)^2(5c-3a-3b)^2}{(b+c-a)(c+a-b)} .
\end{equation}
Equivalently, by \eqref{euler},
\[
 \frac Rr-2=\frac{8D}{P^2}+\frac{1}{P^2}\sum_{\rm cyc}\frac{(a-b)^2(5c-3a-3b)^2}{(b+c-a)(c+a-b)} .
\]
\end{theorem}
\begin{proof}
Let $p=x+y+z$, $q=xy+yz+zx$, and $w=xyz$. Then $P=p$ and $4D=\sum_{\rm cyc}(x-y)^2=2(p^2-3q)$. By \eqref{gap}, $L-3=\frac{pq-9w}{2w}$, so
\[
 L-3-\frac{16D}{P^2}
 =\frac{p^3q-25p^2w+48qw}{2p^2w}.
\]
We use the polynomial identity
\begin{equation}\label{poly}
 p^3q-25p^2w+48qw
 =\sum_{\rm cyc}z(x-y)^2(x+y-3z)^2 ,
\end{equation}
which is the identity in Leep's solution \cite{leep}. For completeness we recall why it holds. Both sides are symmetric homogeneous polynomials of degree five. On substituting $x=y=u$, $z=v$, each side becomes $2u(u-v)^2(2u-v)^2$. Their difference therefore vanishes on each of the planes $x=y$, $y=z$, and $z=x$. Symmetry implies that each corresponding linear factor divides the difference at least twice: after writing $x=m+d$, $y=m-d$, the difference is an even polynomial in $d$ with zero constant term. Since the three linear factors are pairwise relatively prime, their squared product divides the difference. This product has degree six, whereas the difference has degree at most five. Hence the difference is identically zero.

Dividing \eqref{poly} by $2p^2w$ gives
\begin{equation}\label{rem}
 L-3-\frac{16D}{P^2}
 =\frac1{2p^2}\sum_{\rm cyc}\frac{(x-y)^2(x+y-3z)^2}{xy}.
\end{equation}
Finally, $x-y=2(b-a)$ and $x+y-3z=5c-3a-3b$. Substitution yields \eqref{mainid}, and \eqref{euler} gives the second form.
\end{proof}

\section{The sharp inequality and equality cases}\label{sec:sharp}
\begin{corollary}[Aliyev]\label{sharp}
For every nondegenerate triangle,
\begin{equation}\label{sharpeq}
 \frac{a}{b+c-a}+\frac{b}{c+a-b}+\frac{c}{a+b-c}
 \geq 3+16\,\frac{(a-b)^2+(b-c)^2+(c-a)^2}{(a+b+c)^2},
\end{equation}
that is, $\frac Rr\ge2+8\,\frac{(a-b)^2+(b-c)^2+(c-a)^2}{(a+b+c)^2}$. The constants $16$ and $8$ are best possible. Equality holds precisely for side ratios $1:1:1$ and $2:3:3$, up to permutation.
\end{corollary}
\begin{proof}
All summands in \eqref{rem} are nonnegative. Equality requires $(x-y)(x+y-3z)=0$ and its cyclic analogues. If all three variables are distinct, the three linear factors must vanish; adding them gives $-p=0$, which is impossible. Thus two variables coincide; by symmetry let $x=y=u$ and $z=v$. The conditions reduce to $(u-v)(v-2u)=0$, so either $v=u$ or $v=2u$, giving respectively the stated side ratios. Conversely both configurations make every summand vanish.

At $(a,b,c)=(2,3,3)$ we have $L=7/2$, $P=8$, and $D=2$. Any universal coefficient $K$ in place of $16$ must therefore satisfy $7/2\geq3+K/32$, that is, $K\leq16$.
\end{proof}

\begin{remark}
The inequality $\frac Rr\ge2+8\frac{D}{P^2}$ with the best constant $8$ is due to Aliyev, who obtains it as a geometric application of his best-constant algebraic inequality, checking optimality on the triangle $3,3,2$ \cite{aliyev2007,aliyev2009,aliyev2024}. The identity \eqref{mainid}, which is Leep's identity \eqref{poly} written in the side lengths, proves it in one line and shows at once where equality holds.
\end{remark}

\section{Isosceles triangles}\label{sec:iso}
For an isosceles triangle with $b=c$, the exact identity simplifies to
\[
 \frac{a}{2b-a}+\frac{2b}{a}
 =3+\frac{32(a-b)^2}{(a+2b)^2}
 +\frac{4(a-b)^2(3a-2b)^2}{a(2b-a)(a+2b)^2}.
\]
The two squared factors exhibit both equality configurations. Equivalently, on the family $x=y=u$, $z=tu$ with $t>0$, $t\ne1$, the quotient $(L-3)\big/\frac{D}{P^2}$ is
\[
 K=\frac{2(2+t)^2}{t}=16+\frac{2(t-2)^2}{t},
\]
whose minimum $16$ occurs at $t=2$.

\section{Connection with Nesbitt's inequality}\label{sec:nesbitt}
For $u,v,w>0$, Nesbitt's inequality \cite{nesbitt} states that
\[
 N:=\frac{u}{v+w}+\frac{v}{w+u}+\frac{w}{u+v}\geq\frac32.
\]
Set $S=u+v+w$ and $x=v+w$, $y=w+u$, $z=u+v$. Then $p=2S$ and
\[
 N=S\left(\frac1x+\frac1y+\frac1z\right)-3,
 \qquad L=\frac p2\left(\frac1x+\frac1y+\frac1z\right)-\frac32,
\]
so $L-3=N-\frac32$ under this substitution. Both inequalities follow from the arithmetic mean--harmonic mean inequality. However, the triangle problem allows arbitrary positive $x,y,z$, whereas Nesbitt's substitution restricts them to triples satisfying the strict triangle inequalities.

Equation \eqref{rem} now yields the exact identity
\[
 N=\frac32+\frac{1}{S^2}\sum_{\rm cyc}(u-v)^2
 +\frac{1}{2S^2}\sum_{\rm cyc}\frac{(u-v)^2(w-u-v)^2}{(v+w)(w+u)} .
\]
In particular,
\[
 N\geq\frac32+\frac{(u-v)^2+(v-w)^2+(w-u)^2}{S^2}.
\]
The coefficient $1$ is sharp: for $(u,v,w)=(1,1,\varepsilon)$ as $\varepsilon\downarrow0$, we have $N\to2$ while the normalized squared difference tends to $\frac12$. For positive variables equality occurs only at $u=v=w$, because the other equality configuration $x:y:z=1:1:2$ lies on the boundary of the triangle inequalities for $x,y,z$.

\begin{remark}
The classical sum-of-squares form $N=\frac32+\frac12\sum_{\rm cyc}\frac{(u-v)^2}{(u+w)(v+w)}$ gives only the coefficient $\frac12$ in place of $1$, since $(u+w)(v+w)<S^2$. We have not found the refinement with the best coefficient $1$ in the literature; corrections are welcome.
\end{remark}

\section{Conclusion}
The exercise \eqref{orig} is Euler's inequality written in the side lengths. Its sharp quadratic refinement is due to Aliyev, and the polynomial identity behind it is due to Leep. Written in the side lengths, Leep's identity gives the exact deficit \eqref{mainid}: a symmetric nonnegative remainder, an elementary proof of the optimal constant, and a complete description of equality without calculus or a limiting argument.

\end{document}